\documentclass[11pt,reqno]{amsart}
\usepackage{iftex}
\ifPDFTeX
  \usepackage[T1]{fontenc}
  \usepackage[utf8]{inputenc}
\fi
\usepackage{amsmath,amssymb,mathtools}
\usepackage[letterpaper,margin=1.06in]{geometry}
\usepackage[hidelinks,bookmarksnumbered]{hyperref}
\hypersetup{pdftitle={A Liouville theorem for positive harmonic functions on Kähler--Ricci shrinkers},pdfauthor={Jianyu Ou, Xingyu Song, and Ling Wu}}
\numberwithin{equation}{section}
\newtheorem{theorem}{Theorem}[section]
\newtheorem{proposition}[theorem]{Proposition}
\newtheorem{lemma}[theorem]{Lemma}
\newtheorem{corollary}[theorem]{Corollary}
\theoremstyle{remark}
\newtheorem*{remark}{Remark}
\DeclareMathOperator{\Ric}{Ric}
\DeclareMathOperator{\Vol}{Vol}
\DeclareMathOperator{\supp}{supp}
\DeclareMathOperator{\tr}{tr}
\newcommand{\ddc}{dd^c}
\allowdisplaybreaks[2]
\title[Positive harmonic functions on Kähler--Ricci shrinkers]{A Liouville theorem for positive harmonic functions on Kähler--Ricci shrinkers}
\author[J. Ou]{Jianyu Ou}
\address{School of Mathematical Science, Xiamen University, 422 S. Siming Rd., Xiamen, Fujian 361005, P.R. China}
\email{oujianyu@xmu.edu.cn}
\author[X. Song]{Xingyu Song}
\address{School of Mathematical Sciences, Key Laboratory of MEA (Ministry of Education), Shanghai Key Laboratory of PMMP, East China Normal University, Shanghai 200241, China}
\email{xysong@math.ecnu.edu.cn}
\author[L. Wu]{Ling Wu}
\address{School of Mathematics and Statistics, Yancheng Teachers University,\newline 50 Kaifang Avenue, Yancheng 224002, China}
\email{18428000623@163.com}
\subjclass[2020]{Primary 53C55; Secondary 53C21, 58J50}
\keywords{Kähler--Ricci shrinker, harmonic function, Liouville theorem, eigenvalue counting, collapsing Kähler metrics}
\date{}
\begin{document}
\begin{abstract}
In this paper, we show that every positive harmonic function on a complete non-compact gradient Kähler--Ricci shrinker is constant. We also prove that the dimension of the space of harmonic functions of polynomial growth in Kähler-Ricci shrinker is finite. 
\end{abstract}
\maketitle

\section{Introduction}\label{sec:introduction}

The classical Liouville theorem which is named after Joseph Liouville states that any bounded holomorphic function on the complex plane $\mathbb C$ must be constant, which also holds for harmonic functions on $\mathbb R^n.$
It has a huge impact crossing many fields such as complex analysis, partial differential equations, geometry and so on. 
In 1975, S. T. Yau \cite{r33} proved that any bounded harmonic function must be constant on an $n$-dimension manifold with nonnegative Ricci curvature, and later, he and S. Y. Cheng \cite{r7} showed a gradient estimate on the manifold with Ricci curvature lower bounded to give an effective version of the Liouville theorem, where the gradient estimate method plays a crucial role in the study of harmonic function on complete manifolds. Since Yau's seminal paper, the Liouville type property and the gradient method have been generalized to many partial differential equations on manifolds.

We denote the complex dimension of the shrinker by $m$. Gradient shrinkers give self-similar solutions of the Ricci flow and occur as singularity models \cite{r12,r28,r27,r10}. For the weighted measure $e^{-f}dV$, the natural Laplacian is $\Delta_f=\Delta-\langle\nabla f,\nabla\cdot\rangle$, with Bakry--Émery tensor $\Ric_f=\Ric+\nabla^2 f$ \cite{r1}. Weighted Liouville theorems are known under several conditions on the potential and the weighted curvature \cite{r4,r24}. In particular, positive $f$-harmonic functions on shrinkers are constant \cite{r11}. For an ordinary harmonic function the drift term can persist. Local gradient estimates involving $\sup |\nabla f|$ \cite{r30} also lose strength on expanding balls because the potential grows quadratically \cite{r5}.

On a Kähler--Ricci shrinker, harmonic functions of finite Dirichlet energy are constant \cite{r23}. In complex dimension two the conclusion is known for bounded harmonic functions \cite{r26}. Mai-Ou proved a bounded Liouville theorem for gradient shrinkers with constant scalar curvature \cite{r21}. Our first result concerns all positive harmonic functions.
\begin{theorem}\label{thm:liouville}
Every positive harmonic function on a complete connected gradient shrinking Kähler--Ricci soliton is constant.
\end{theorem}
Adding a constant to a bounded harmonic function shows that it too is constant.

Fix $o\in M$. For $d\ge0$ let $H_d(M)$ be the real vector space of harmonic functions satisfying
\[
 |u(x)|\le C_u\bigl(1+d_g(o,x)\bigr)^d,\qquad x\in M.
\]
Yau's dimension question \cite{r34} concerns these spaces under nonnegative Ricci curvature. Colding-Minicozzi \cite{CM96} called it Liouville property. Following work of Li-Tam \cite{r16,r17}, Colding-Minicozzi proved finite dimensionality \cite{CM1997, r8}. In real dimension $n$, the bound $C(n)d^{n-1}$ for $d\ge1$ was obtained in the work of Colding-Minicozzi \cite{r9} and Li \cite{r15}. In the linear growth case the sharp bound is $n+1$, with rigidity in the equality case \cite{r16,r6}. On shrinkers, finite dimensionality is known under quadratic scalar curvature decay \cite{r32} or constant scalar curvature \cite{r21}.

On Kähler--Ricci shrinkers, Munteanu-Wang \cite{r25} proved finite dimensionality for holomorphic functions of polynomial growth. He-Ou \cite{r13} showed that the expansion of such a function of growth order at most $d$ involves only eigenvalues of $-\Delta_f$ at most $d/2$. Under bounded curvature they also obtained polynomial dimension bounds for holomorphic functions and forms \cite{r14}.

For an ordinary harmonic function $u$, the soliton identities and the polarized Bochner formula give
\[
 \Delta\langle\nabla f,\nabla u\rangle=-2\langle\Ric,\nabla^2u\rangle.
\]
The harmonic equation controls the trace of $\nabla^2u$ but need not make the right hand side vanish. We use the geometry of the Fano fibration to obtain the following estimate.
\begin{theorem}\label{thm:dimension}
Let $(M,g,J,f)$ be a complete connected noncompact gradient shrinking Kähler--Ricci soliton. There exist constants $C_M,A_M>0$, depending only on the soliton, such that
\begin{equation}\label{eq:dimension}
 \dim_{\mathbb R}H_d(M)\le C_M(1+d)^{A_M},\qquad d\ge0.
\end{equation}
\end{theorem}

Let $\pi:M\to Y$ be the Fano fibration of Sun-Zhang \cite{r31} and let $k=\dim_{\mathbb C}Y$. When $k=1$, the quadratic volume bound of Li-Zhang \cite{r19} implies parabolicity. For $k\ge2$, pushing the harmonic equation forward gives a $\ddc$-closed $(k-1,k-1)$-current. In general this gives no scalar equation for the fiber average.

We instead estimate how much of the $L^2$ norm is lost by averaging along the fibers. After rescaling, a sequence of Dirichlet functions with bounded energy converges to zero in $L^2$ whenever its fiber averages do. This gives a weighted Poincar\'e inequality on sublevel sets of $f$. We then show that the standard deviation of a nonconstant harmonic function grows faster than its mean, which contradicts positivity along a suitable sequence of levels. For Theorem~\ref{thm:dimension}, a quantitative form of the same averaging estimate allows us to count dimensions on $Y$. We obtain $A_M=2k(2/\gamma)^k$, where $\gamma$ is given by Lemma~\ref{lem:holder}.

Sections~\ref{sec:preliminaries} and~\ref{sec:geometry} describe the fibration and the rescaling. We prove the estimates for fiber averages in Sections~\ref{sec:compactness} and~\ref{sec:mass}, and study the scalar curvature term and sublevel volumes in Section~\ref{sec:curvature}. The last two sections prove Theorems~\ref{thm:liouville} and~\ref{thm:dimension}, respectively.

\section{Preliminaries}\label{sec:preliminaries}

\subsection{Gradient shrinking Kähler--Ricci solitons (short by Kähler-Ricci shrinker)}
A gradient shrinking Kähler--Ricci soliton $(M,g,J,f)$ is a Kähler manifold with a smooth real potential $f$ satisfying $\Ric+\nabla^2 f=\lambda g$ for some $\lambda>0$. Throughout, $M$ is complete and connected. We rescale $g$ and add a constant to $f$ so that
\begin{equation}\label{eq:shrinker}
 \Ric+\nabla^2 f=\tfrac12g,\qquad R+|\nabla f|^2=f,\qquad \Delta f=m-R,
\end{equation}
where $R$ is the real scalar curvature and $\Delta=\operatorname{div}\nabla$. Tracing the soliton equation gives the last identity. Taking the divergence of $\Ric+\nabla^2 f=\tfrac12g$ and using the contracted Bianchi identity then gives $\nabla R=2\Ric(\nabla f,\cdot)$.

Now we just see the case that $M$ is noncompact. By Li-Zhang \cite[Theorem~1.1]{r20}, the scalar curvature satisfies $0\le R\le R_*:=\sup_M R<\infty$ in our normalization. For a fixed $o\in M$, the estimates of Cao-Zhou \cite{r5} give
\[
 \tfrac14(r-C)_+^2\le f(x)\le\tfrac14(r+C)^2,\qquad r=d_g(o,x),
\]
for a constant $C$ depending on the soliton and $o$. In particular, $f$ is proper. The soliton equation makes $\nabla^2 f$ invariant under $J$, so $X$ is real holomorphic and $JX$ is Killing.

We use $\omega=g(J\cdot,\cdot)$, $dV=\omega^m/m!$ and $d^c v=-dv\circ J$. Then $\ddc=2\sqrt{-1}\,\partial\bar\partial$ and $\iota_X\omega=d^cf$, hence $\mathcal L_X\omega=\ddc f$. With these conventions the Kähler trace identity is
\[
 \ddc v\wedge\frac{\omega^{m-1}}{(m-1)!}=(\Delta v)\,dV.
\]

\subsection{The Fano fibration of a shrinker}
A Fano fibration is a projective surjection $\pi:M\to Y$ from a smooth quasi-projective variety onto a normal quasi-projective variety such that $\pi_*\mathcal O_M=\mathcal O_Y$ and $-K_M$ is relatively ample \cite[Definition~2.1]{r31}. Projectivity gives compact fibers, and the sheaf identity gives connectedness by Stein factorization. On a regular fiber $F$, adjunction gives $-K_F=(-K_M)|_F$. Thus relative ampleness implies that $F$ is Fano.

Sun-Zhang \cite[Theorem~3.1]{r31} show that a Kähler--Ricci shrinker carries a natural quasi-projective structure and a polarized Fano fibration. Its base is the normal irreducible affine variety $Y=\operatorname{Spec}\Gamma(M,\mathcal O_M)$, where the ring consists of algebraic regular functions. The closure of the flow of $JX$ is a compact torus acting equivariantly on the fibration. The polarization gives an affine embedding $Y\subset\mathbb C^N$ with coordinates $z_1,\ldots,z_N$ of positive weights $w_1,\ldots,w_N$ for $X$. Thus
\[
 X(\pi^*z_j)=w_j\pi^*z_j,\qquad
 (\pi^*z_j)\circ\Phi_t=e^{tw_j}\pi^*z_j.
\]
As $t\to-\infty$, the induced flow on $Y$ contracts it to the vertex. We use the same notation for a base function and its pullback when the domain is clear.

Put $k=\dim_{\mathbb C}Y$ and $\ell=m-k$. Since $M$ is noncompact and $\pi$ is proper, $1\le k\le m$. The number $\ell$ is the dimension of a regular fiber. For example, for the shrinker of Feldman-Ilmanen-Knopf on $\operatorname{Bl}_0\mathbb C^2$ \cite{fik}, the fibration is the blow-down to $\mathbb C^2$. Its regular fibers are points, while the fiber over the origin is the exceptional curve $\mathbb{CP}^1$.

\subsection{Integration along the fibers}
Let $Y_{\rm reg}$ denote the smooth locus of $Y$. By generic smoothness there is a connected dense Zariski open set $Y^\circ\subset Y_{\rm reg}$ over which $\pi$ is a submersion. Write $F_y=\pi^{-1}(y)$. The complement of $Y^\circ$ and its inverse image have zero volume for smooth volume forms on the respective regular loci. Since $\omega$ is closed, fiber integration gives a constant
\[
 V_F=\int_{F_y}\frac{\omega^\ell}{\ell!}>0,\qquad y\in Y^\circ.
\]
For a smooth function $v$ on $M$, its fiber average with respect to $\omega$ is the function on $Y^\circ$ given by
\[
 (Pv)(y)=\frac{1}{V_F}\int_{F_y}v\,\frac{\omega^\ell}{\ell!}.
\]

To push the Laplace equation to $Y$, we use the trace identity above. For a smooth form $\eta$ on $M$, the pushforward current is defined by $\langle\pi_*\eta,\varphi\rangle=\int_M\eta\wedge\pi^*\varphi$ for compactly supported smooth test forms $\varphi$ of complementary degree on $Y$. At singular points we use test forms induced from a local embedding. Properness makes their pullbacks compactly supported. Since $\pi$ is holomorphic, integration by parts gives
\begin{equation}\label{eq:pushed-laplacian}
 \ddc\,\pi_*\!\left(v\,\frac{\omega^{m-1}}{(m-1)!}\right)
   =\pi_*\bigl((\Delta v)\,dV\bigr).
\end{equation}
The current inside $\ddc$ has bidegree $(k-1,k-1)$. When $k=1$, it agrees with $V_F Pv$ on $Y^\circ$.

\section{The rescaled metric and its potential}\label{sec:geometry}
We use the soliton flow to view large sublevel sets on a fixed domain. Write $T=1/\tau\ge1$. Pull back the metric by $\Phi_{\log T}$ and divide it by $T$, so that lengths are measured in units of $\sqrt T$. The resulting Kähler form is
\begin{equation}\label{eq:rescaled-form}
 A_\tau=\tau\Phi_{\log(1/\tau)}^*\omega.
\end{equation}
For example, on $\mathbb C^k\times F^\ell$ with $F$ compact Kähler--Einstein and $\Ric_F=g_F/2$, the normalized potential is $f(z,y)=|z|^2/4+\ell$. Hence $\Phi_{\log T}(z,y)=(\sqrt T\,z,y)$ and
\[
 A_{1/T}=\omega_{\mathbb C^k}+T^{-1}\omega_F.
\]
The base stays on a fixed scale and the fiber volumes acquire the factor $T^{-\ell}$. For the general fibration we use the following potential formula and horizontal lower bound.
\begin{proposition}\label{prop:fibration}
There is a continuous proper function $h$ on $Y$ whose pullback is plurisubharmonic and satisfies
\[
 0\le f-\pi^*h\le R_*,\qquad (\pi^*h)\circ\Phi_t=e^t\pi^*h.
\]
For $0<\tau\le1$, the rescaled form has the potential representation
\begin{equation}\label{eq:rescaled-potential}
 A_\tau=\tau\omega+\ddc p_\tau,\qquad
 p_\tau=\tau\int_0^{\log(1/\tau)}f\circ\Phi_s\,ds.
\end{equation}
On each relatively compact domain of $M$, for any ambient Kähler form $\beta$ defined near the image of its closure, there are constants $c,C>0$ independent of $\tau$ such that
\begin{equation}\label{eq:horizontal}
 A_\tau\ge c\pi^*\beta,\qquad \|p_\tau-\pi^*h\|_\infty\le C\tau(1+|\log\tau|).
\end{equation}
\end{proposition}
\begin{proof}
Holomorphicity of the flow gives $\partial_s\Phi_s^*\omega=\ddc(f\circ\Phi_s)$. Integration from $0$ to $\log(1/\tau)$ gives \eqref{eq:rescaled-potential}. To identify the limiting potential, observe that
\[
 \partial_t(e^{-t}f\circ\Phi_t)=-e^{-t}R\circ\Phi_t.
\]
Since $0\le R\le R_*$, the limit of $e^{-t}f\circ\Phi_t$ exists uniformly, with error at most $R_*e^{-t}$. Integrating this estimate against $\tau e^t\,dt$ on $[0,\log(1/\tau)]$ shows that $p_\tau$ has the same limit locally uniformly. The limit is plurisubharmonic since $\ddc p_\tau\ge-\tau\omega$. By the maximum principle it is constant on each irreducible component of a compact fiber, hence on the whole fiber by connectedness. We write the limit as $\pi^*h$. Properness of $\pi$ gives continuity of $h$.

Shifting the flow parameter gives the homogeneity of $h$. At time zero the error bound gives $0\le f-\pi^*h\le R_*$, so $h$ is proper. The integrated estimate above reads
\[
 0\le p_\tau-(1-\tau)\pi^*h\le R_*\tau\log(1/\tau).
\]
This proves the second estimate in \eqref{eq:horizontal}. The first follows from Li-Zhang \cite[Proposition~4.4]{r19} and the equivalence of ambient metrics on compact sets.
\end{proof}

\section{Dirichlet energy and collapse along the fibers}\label{sec:compactness}

On the product $\mathbb C^k\times F$ the vertical part of the Dirichlet energy is multiplied by $\tau^{-1}$. Poincar\'e's inequality on $F$ then gives
\[
 \|v-\pi^*(Pv)\|_{L^2}^2\le C_F\tau E_{A_\tau}(v),
\]
where both integrals use the product volume. For a general fibration we first prove the corresponding loss tends to zero for reference metrics that restrict to $\tau\omega$ on each regular fiber. The argument also accounts for the volume near the singular fibers.

In the affine embedding given by the weighted coordinates, set
\[
 \rho=\sum_{j=1}^N|z_j|^2,\qquad \beta=\ddc\rho,\qquad
 D=\{\rho<1\}\Subset Y,\qquad \Omega=\pi^{-1}(D).
\]
Properness of $\pi$ gives $\Omega\Subset M$. The positivity of the weights gives
\[
 X(\rho\circ\pi)=2\sum_{j=1}^N w_j|z_j\circ\pi|^2>0\qquad\text{on }\partial\Omega.
\]
Hence $\partial\Omega$ is smooth. It is weakly pseudoconvex since $\ddc(\rho\circ\pi)=\pi^*\beta\ge0$. The same construction applies to $D=\{\rho<a\}$ for any fixed $a>0$ by rescaling the affine coordinates. We fix the scale of the coordinates so that $\{h\le1\}\Subset D$.

Write $D_{\rm reg}=D\cap Y_{\rm reg}$ and take integrals on $D$ over $D_{\rm reg}$. By \eqref{eq:rescaled-potential}, the restriction of $A_\tau$ to $F_y$ represents $\tau[\omega|_{F_y}]$. Its volume is therefore $\tau^\ell V_F$. To compensate for this factor, for a Kähler form $A$ on $\Omega$ we use
\[
 d\mu_A=\tau^{-\ell}\frac{A^m}{m!},\quad
 \|v\|_A^2=\int_\Omega |v|_A^2\,d\mu_A,\quad
 E_A(v)=\int_\Omega |dv|_A^2\,d\mu_A
 =\tau^{-\ell}\int_\Omega dv\wedge d^cv\wedge\frac{A^{m-1}}{(m-1)!}.
\]
We use the same norm for tensors. On the base we use the usual volume $dV_\beta=\beta^k/k!$ and write $\|\cdot\|_\beta$ for the norm in $L^2_\beta=L^2(D_{\rm reg},dV_\beta)$. For a Kähler form $\chi$ on $D_{\rm reg}$ we write
\[
 E_\chi(W)=\int_{D_{\rm reg}}dW\wedge d^cW\wedge\frac{\chi^{k-1}}{(k-1)!}.
\]
The space $H^1_0$ is the closure of smooth compactly supported functions in the corresponding Sobolev norm. Smooth functions on $Y$ are locally restrictions of smooth ambient functions.

\begin{lemma}\label{lem:regularization}
On a fixed neighborhood of $\overline D$ there are smooth strictly plurisubharmonic functions $h_s$ such that
\[
 h_s\longrightarrow h\quad\text{uniformly as }s\to0,\qquad
 c_0\beta\le\chi_s:=\ddc h_s\le C_s\beta,
\]
where $c_0>0$ is independent of $s$.
\end{lemma}

\begin{proof}
By \eqref{eq:rescaled-potential} and \eqref{eq:horizontal}, $\tau\omega+\ddc p_\tau\ge c\pi^*\beta$ and $p_\tau\to\pi^*h$ locally uniformly. Passing to the limit and using local holomorphic sections over the regular values of $\pi$, we obtain $\ddc h\ge c\beta$ there. Since $Y$ is normal and $h$ is continuous, $h-c\rho$ extends as a plurisubharmonic function across the exceptional analytic set. Thus $h-c_0\rho$ is strictly plurisubharmonic for $c_0=c/2$. Apply Smith's version of Richberg's approximation theorem on complex spaces~\cite{r29} to $h-c_0\rho$ and add $c_0\rho$ to the approximants.
On a smaller fixed neighborhood of $\overline D$, smoothness gives the upper bound for each $s$.
\end{proof}

\subsection{Fiber integration for the reference metrics}

Let $\overline Y\subset\mathbb P^N$ be the projective closure in the chosen affine embedding, and let $L_{\rm FS}$ be the Friedrichs Laplacian on $\overline Y_{\rm reg}$ for the induced Fubini--Study metric. By Li-Tian \cite[Theorem~4.1 and Corollary~5.4]{r18}, the scalar Sobolev spaces $H^1$ and $H^1_0$ there coincide, and $\operatorname{Tr}(e^{-tL_{\rm FS}})\le Ct^{-k}$ for $0<t<1$. See also \cite[Theorem~4.1 and Corollary~4.2]{r2}.

On a neighborhood of $\overline D$, the Fubini--Study metric and $\beta$ are uniformly equivalent. An $H^1(D_{\rm reg},\beta)$ function supported in a compact subset of $D$ thus belongs to $H^1_0(D_{\rm reg},\beta)$. Indeed, extend it by zero, approximate on $\overline Y_{\rm reg}$, and multiply the approximants by an ambient cutoff supported in $D$ and equal to one near the support of the function. Extension by zero also embeds $H^1_0(D_{\rm reg},\beta)$ continuously in the projective form domain. The heat trace bound gives compactness of this domain in $L^2$ and hence compactness on $D_{\rm reg}$.

For $v\in C_c^\infty(\Omega)$, the average with respect to $A_\tau$ is
\[
 (P_\tau v)(y)=\frac{1}{\tau^\ell V_F}\int_{F_y}v\,\frac{A_\tau^\ell}{\ell!},\qquad y\in D\cap Y^\circ.
\]
The reference form $B_{\tau,s}=\tau\omega+\pi^*\chi_s$ restricts to $\tau\omega$ on $F_y$, so its average is $Pv$ for every $s,\tau$. We regard both averages as functions defined almost everywhere on $D_{\rm reg}$.

We estimate their derivatives by fiber integration. Let $\Theta$ be a smooth closed strongly positive $(\ell,\ell)$-form on $\Omega$ with $\int_{F_y}\Theta=V_F$ on the regular fibers. For $v\in C_c^\infty(\Omega)$, let $W=V_F^{-1}\pi_*(v\Theta)$ on $D_{\rm reg}$ in the sense of distributions. It is represented by the bounded fiber average computed over $Y^\circ$. Indeed, $M\setminus\pi^{-1}(Y^\circ)$ has zero volume in the integral against each test form. For $\chi=\beta$ or $\chi=\chi_s$ we claim that
\begin{equation}\label{eq:pushforward-energy}
 V_F E_\chi(W)\le
 \int_\Omega dv\wedge d^cv\wedge\Theta\wedge\pi^*\frac{\chi^{k-1}}{(k-1)!},
 \qquad W\in H^1_0(D_{\rm reg},\chi).
\end{equation}
To see this, put $S=\Theta\wedge\pi^*(\chi^{k-1}/(k-1)!)$ and test against a real one-form $\alpha\in C_c^\infty(D_{\rm reg},T^*D_{\rm reg})$, with $\alpha^c=-\alpha\circ J$. Proper pushforward commutes with $d$. The distributional pairing of $V_F dW$ with $\alpha$ is therefore $\int_\Omega dv\wedge\pi^*\alpha^c\wedge S$. By Cauchy--Schwarz for the positive form $S$, its square is at most
\[
 \left(\int_\Omega dv\wedge d^cv\wedge S\right)
 \left(\int_\Omega\pi^*(\alpha\wedge\alpha^c)\wedge S\right)
 =\left(\int_\Omega dv\wedge d^cv\wedge S\right)V_F\|\alpha\|_{L^2(\chi)}^2.
\]
Duality gives the energy bound on all of $D_{\rm reg}$. The support of $W$ lies in $\pi(\supp v)\Subset D$, so the preceding density result gives the asserted boundary condition. The energy inequality also holds over any open subset of $D$, by testing there.

For any Kähler form $A\ge c\pi^*\beta$ on $\Omega$, comparison of mixed powers gives the first inequality below. For $A=A_\tau$, the mixed form pushes forward to $V_F dV_\beta$, so Jensen's inequality on each fiber gives the second.
\begin{equation}\label{eq:fiber-density}
 \tau^{-\ell}\frac{A^\ell}{\ell!}\wedge\pi^*dV_\beta\le C\,d\mu_A,\qquad
 V_F\|P_\tau v\|_\beta^2\le C\|v\|_{A_\tau}^2.
\end{equation}
Here the constants are uniform in $\tau$ by \eqref{eq:horizontal}. In particular $P_\tau$ extends from smooth compactly supported functions to $L^2(\Omega,d\mu_{A_\tau})$ with values in $L^2_\beta$.

\begin{lemma}\label{lem:fiber-variance}
Fix $s$ and write $B=B_{\tau,s}$. For every $v\in H^1_0(\Omega,B)$ we have $V_F E_{\chi_s}(Pv)\le E_B(v)$ and
\begin{equation}\label{eq:fiber-variance}
 0\le \|v\|_B^2-V_F\int_D(Pv)^2\,\frac{\chi_s^k}{k!}
 \le o_s(1) E_B(v),
\end{equation}
where $o_s(1)\to0$ as $\tau\to0$, uniformly in $v$.
\end{lemma}
\begin{proof}
The energy bound follows from \eqref{eq:pushforward-energy} with $\Theta=\omega^\ell/\ell!$, for which $W=Pv$. Its right side is one of the nonnegative terms in $E_B(v)$. For the squared norm, expand
\[
 d\mu_B=\sum_{j=0}^k\tau^{k-j}\frac{\omega^{m-j}}{(m-j)!}\wedge\frac{\pi^*\chi_s^j}{j!}.
\]
Write $d\nu_s=(\omega^\ell/\ell!)\wedge\pi^*(\chi_s^k/k!)$ for the leading term. Fiber integration gives the exact identity
\[
 \|v\|_B^2-V_F\int_D(Pv)^2\frac{\chi_s^k}{k!}
 =\int_\Omega |v-\pi^*(Pv)|^2\,d\nu_s
   +\int_\Omega v^2(d\mu_B-d\nu_s).
\]
To estimate the two terms uniformly, take $\tau_i\downarrow0$ and $E_{B_{\tau_i,s}}(v_i)\le1$. We first show that a subsequence converges in $L^2(d\nu_s)$. 

For $|I|=j$ put $F_I=\pi^*(dz_{i_1}\wedge\cdots\wedge dz_{i_j})$, including $F_\varnothing=1$. Since $\chi_s\asymp_s\beta$, the density of the $j$th term in the volume expansion is comparable relative to $dV_\omega$ to $\tau_i^{k-j}\sum_{|I|=j}|F_I|_\omega^2$. On zero-trace $(j,0)$-forms the fixed-domain estimate $\|\alpha\|_{H^1(\omega)}\le C\|\bar\partial\alpha\|_{L^2(\omega)}$ follows from the injective symbol, the Gårding inequality and compactness. Its kernel is trivial by holomorphic continuation after extension by zero. As $\bar\partial(v_iF_I)=\bar\partial v_i\wedge F_I$ and $B_{\tau_i,s}\le C_s\omega$, this gives
\[
 \sum_{|I|\le k}\tau_i^{k-|I|}\|v_iF_I\|_{H^1(\omega)}^2
 \le C_s\int_\Omega |dv_i|_\omega^2\,d\mu_{B_{\tau_i,s}}\le C_s.
\]
By Rellich compactness all the weighted forms on the left, with weights $\tau_i^{(k-|I|)/2}$ before squaring, converge in $L^2(\omega)$ along one subsequence. The terms with $|I|=k$ have weight one. The density comparison therefore makes $v_i$ Cauchy in $L^2(d\nu_s)$.

Over the regular values, $d\nu_s$ is a smooth positive density and the vertical differential satisfies $|d_Fv_i|_\omega^2\le\tau_i|dv_i|_{B_{\tau_i,s}}^2$. Since $d\nu_s\le d\mu_{B_{\tau_i,s}}$, the limit has zero weak derivative in the fiber directions. In submersion coordinates it is constant along almost every fiber patch, and the regular fibers are connected. The map $v\mapsto\pi^*(Pv)$ is the orthogonal projection in $L^2(d\nu_s)$ onto functions constant along the fibers. It fixes the limit, so the first term in the displayed difference tends to zero. 

For $|I|<k$, local $L^2$ convergence of $v_i$ over regular values and the factor $\tau_i^{(k-|I|)/2}$ force the limit of the weighted form to vanish there. The exceptional set has zero $\omega$-volume, so its global $L^2$ limit is zero as well. The density comparison now shows that the second term tends to zero. The sequential criterion and homogeneity give \eqref{eq:fiber-variance}.
\end{proof}

\subsection{Variation of the energy form}

Fix $\tau$ and consider a smooth path $A(t)=A(0)+t\ddc\psi>0$, $0\le t\le1$, with $\psi\in C^\infty(\overline\Omega)$. We use the K\"ahler--Reilly identity to estimate the variation of the energy by $\operatorname{osc}_\Omega\psi$.

\begin{lemma}\label{lem:reilly}
Let $A$ be a K\"ahler form smooth up to the boundary, and let $v\in C^\infty(\overline\Omega)$ vanish on $\partial\Omega$. For $m\ge2$,
\begin{equation}\label{eq:reilly}
 \int_\Omega |\ddc v|_A^2\,\frac{A^m}{m!}
 +\int_{\partial\Omega}d^cv\wedge\ddc v\wedge\frac{A^{m-2}}{(m-2)!}
 =\int_\Omega(\Delta_A v)^2\,\frac{A^m}{m!},
\end{equation}
where the boundary integrand is nonnegative. For $m=1$ the identity holds with the boundary term omitted. Along the path $A(t)$,
\begin{equation}\label{eq:energy-variation}
 |\dot E_{A(t)}(v)|\le(\operatorname{osc}_\Omega\psi)\|\Delta_{A(t)}v\|_{A(t)}^2.
\end{equation}
\end{lemma}

\begin{proof}
For $m=1$, $\ddc v=(\Delta_Av)A$ and $E_{A(t)}$ is independent of $t$. Suppose $m\ge2$. Diagonalizing $\ddc v$ in an $A$-unitary frame gives
\[
 (\ddc v)^2\wedge\frac{A^{m-2}}{(m-2)!}
 =\bigl((\Delta_Av)^2-|\ddc v|_A^2\bigr)\frac{A^m}{m!}.
\]
Stokes' theorem gives \eqref{eq:reilly}. Near $\partial\Omega$, write $v=ar$ with $r=\rho\circ\pi-1$. The restriction of $d^cv\wedge\ddc v$ to $T\partial\Omega$ equals $a^2d^cr\wedge\ddc r$. The Levi form of $r$ is nonnegative on the complex tangent space, giving the claimed boundary sign.

Differentiating $E_{A(t)}(v)$ and integrating by parts twice, using $v|_{\partial\Omega}=0$, yields
\[
 \begin{aligned}
 \dot E_{A(t)}(v)
 &=\int_\Omega\psi\bigl(|\ddc v|_{A(t)}^2-(\Delta_{A(t)}v)^2\bigr)\,d\mu_{A(t)}\\
 &\quad+\tau^{-\ell}\int_{\partial\Omega}\psi\,d^cv\wedge\ddc v\wedge\frac{A(t)^{m-2}}{(m-2)!}.
 \end{aligned}
\]
Add a constant to $\psi$ so that $0\le\psi\le\operatorname{osc}_\Omega\psi$. By \eqref{eq:reilly}, both the sum of the nonnegative terms and the integral of $\psi(\Delta_{A(t)}v)^2$ lie between zero and $(\operatorname{osc}_\Omega\psi)\|\Delta_{A(t)}v\|_{A(t)}^2$. This gives \eqref{eq:energy-variation}.
\end{proof}

\section{Comparison with the reference metric}\label{sec:mass}

Write $A=A_\tau$, $B=B_{\tau,s}$ and $G=(A+B)/2$. To apply Lemma~\ref{lem:fiber-variance} to $A$, we need to compare both the volumes and the fiber averages for $A$ and $B$. Integration by parts in the difference of their potentials requires two derivatives of the test function. We first approximate a function of bounded energy by one whose complex Hessian we can estimate in $G$. The choice of $G$ ensures that $A,B\le2G$. Put
\[
 \delta=\tau+\|p_\tau-\pi^*h\|_\infty+\|\pi^*(h_s-h)\|_\infty.
\]
By \eqref{eq:horizontal}, $\delta$ can be made arbitrarily small by choosing $s$ and then $\tau$ small. Below we take $\delta\le1$.

\begin{lemma}\label{lem:comparison-test}
For each smooth Dirichlet function $v$ there is a smooth Dirichlet function $u$ such that
\[
 E_G(u)\le E_A(v),\qquad
 \|u-v\|_A^2+\delta^2\|\ddc u\|_G^2\le C_m\delta E_A(v).
\]
\end{lemma}
\begin{proof}
Join $A$ to $G$ by $A(t)=(1-t)A+tG$. Its potential varies with speed $\psi=(\pi^*h_s-p_\tau)/2$, with $\operatorname{osc}\psi\le\delta$. For $0<t\le1$ let $u_t$ minimize
\[
 E_{A(t)}(\phi)+\frac{\|\phi-v\|_A^2}{a t},\qquad \phi\in H^1_0(\Omega),\qquad a=2^m\delta.
\]
The Euler equation is $-\Delta_{A(t)}u_t=(v-u_t)(d\mu_A/d\mu_{A(t)})/(at)$. Since $A(t)\ge A/2$, the density ratio is at most $2^m$. By \eqref{eq:energy-variation},
\[
 \dot E_{A(t)}(u_t)\le\delta\|\Delta_{A(t)}u_t\|_{A(t)}^2
 \le\frac{\|u_t-v\|_A^2}{at^2},
\]
where the dot holds the test function fixed. The minimum is therefore nonincreasing because the derivative of the penalty at fixed $u_t$ cancels this upper bound. Indeed the Dirichlet problem is smooth in $t>0$ for fixed $s,\tau$, and terms containing $\dot u_t$ vanish by the Euler equation. Taking $\phi=v$ bounds the minimum by $E_{A(t)}(v)$, which tends to $E_A(v)$ as $t\downarrow0$. At $t=1$ this proves $E_G(u_1)+\|u_1-v\|_A^2/a\le E_A(v)$. The Euler equation and \eqref{eq:reilly} now give the asserted Hessian bound for $u=u_1$. Elliptic regularity gives smoothness up to the boundary.
\end{proof}

For a smooth real $q$ on $\overline\Omega$, we will use the following integration by parts. If $S$ is a product of $m-1$ closed semipositive $(1,1)$-forms each bounded by $2G$, and $u$ is smooth and vanishes on $\partial\Omega$, then
\begin{equation}\label{eq:mixed-comparison}
 \tau^{-\ell}\left|\int_\Omega u^2\ddc q\wedge S\right|
 \le C_m\operatorname{osc}_\Omega(q)\big(E_G(u)+\|u\|_G\|\ddc u\|_G\big).
\end{equation}
Indeed, move $\ddc$ onto $u^2$ after subtracting a constant from $q$. Both boundary terms vanish, and $\ddc(u^2)=2du\wedge d^cu+2u\ddc u$.

The approximant $u$ in Lemma~\ref{lem:comparison-test} preserves both the norm and the fiber average up to the same error.
\begin{equation}\label{eq:compare-average}
 \big|\|u\|_B-\|v\|_A\big|+\|Pu-P_\tau v\|_\beta\le C\sqrt{\delta E_A(v)}.
\end{equation}
To see the norm estimate, set $e=\sqrt{\delta E_A(v)}$. Factor $G^m-A^m$ and $G^m-B^m$. Each difference contains a factor with potential of oscillation at most $\delta$. Applying \eqref{eq:mixed-comparison} to both expansions gives
\[
 \big|\|u\|_G^2-\|u\|_A^2\big|+\big|\|u\|_G^2-\|u\|_B^2\big|
 \le Ce(e+\|u\|_G).
\]
If $\|u\|_G>e$, divide by the sum of the respective norms. Otherwise all three norms are at most $Ce$. The norm estimate follows since $\|u-v\|_A\le Ce$.

When $\ell=0$, $Pu=P_\tau u$ since each regular fiber is a point. For $\ell\ge1$, integrate the difference $A^\ell-B^\ell$ against $u$ on each compact regular fiber. Move $\ddc$ onto $u$ and bound the remaining mixed powers by a multiple of $G|_{F_y}^{\ell-1}$. Since $G|_{F_y}$ also has volume $\tau^\ell V_F$, Cauchy--Schwarz for its normalized volume, followed by integration in $y$ using \eqref{eq:fiber-density} for $G\ge c\pi^*\beta$, gives $\|Pu-P_\tau u\|_\beta\le C\delta\|\ddc u\|_G\le Ce$. Equation \eqref{eq:fiber-density} bounds $\|P_\tau(u-v)\|_\beta$, proving \eqref{eq:compare-average}.

\subsection{Compactness of fiber averages}

\begin{lemma}\label{lem:average-compactness}
For all sufficiently small $\tau$ and every $v\in H^1_0(\Omega,A_\tau)$, we have
\[
 P_\tau v\in H^1_0(D_{\rm reg},\beta),\qquad
 \|P_\tau v\|_\beta^2+E_\beta(P_\tau v)\le C E_{A_\tau}(v),
\]
where $C$ is independent of $\tau$. In particular, if
$\sup_\tau E_{A_\tau}(v_\tau)<\infty$, then the fiber averages $P_\tau v_\tau$
are precompact in $L^2_\beta$. If $\tau\to0$, the energies stay bounded, and $P_\tau v_\tau\to0$ in $L^2_\beta$, then $\|v_\tau\|_{A_\tau}\to0$.
\end{lemma}

\begin{proof}
Apply \eqref{eq:pushforward-energy} with $\Theta=\tau^{-\ell}A_\tau^\ell/\ell!$ and $\chi=\beta$, so $W=P_\tau v$. The horizontal lower bound $A_\tau\ge c\pi^*\beta$ bounds the right side by $CE_{A_\tau}(v)$. The Dirichlet inequality for $\beta$ bounds the $L^2$ norm of the average. To see it, integrate $\Delta_\beta\rho=k$ against the square of a compactly supported test function and use the bound on $|d\rho|_\beta$, then pass to the closure. Density extends both bounds to Dirichlet data, and the compact embedding on the base gives precompactness.

We next estimate the norm of $v$ in terms of its average. On the base we claim that for every $0<a\le1$ there is a constant $K(a)\ge1$ such that, for all sufficiently small $s$,
\begin{equation}\label{eq:base-criterion}
 \int W^2\chi_s^k\le a E_{\chi_s}(W)+K(a)\|W\|_\beta^2,
 \qquad W\in H^1_0(D_{\rm reg},\chi_s).
\end{equation}
We prove \eqref{eq:base-criterion} by replacing one factor of $\chi_s$ at a time. Let $g$ be smooth near $\overline D$, with $\|h_s-g\|_\infty\le a$, $a>0$, and $\ddc g\le K\beta$ for some $K\ge0$. For a closed positive $(k-1,k-1)$-form $S$ on $D_{\rm reg}$ and $W\in C_c^\infty(D_{\rm reg})$,
\begin{equation}\label{eq:base-factor}
 \int W^2\chi_s\wedge S\le 3a\int dW\wedge d^cW\wedge S+3K\int W^2\beta\wedge S.
\end{equation}

Indeed, $w=2a+g-h_s$ lies between $a$ and $3a$. Expanding $w^2d(W/w)\wedge d^c(W/w)$ and integrating by parts gives
\[
 \int \frac{W^2}{w}(\chi_s-\ddc g)\wedge S\le\int dW\wedge d^cW\wedge S.
\]
This implies \eqref{eq:base-factor}. For mixed powers of $\chi_s$ and $\beta$, it extends by density to $H^1_0(D_{\rm reg},\chi_s)$ since these metrics are equivalent for fixed $s$.

Write $M_j=\int W^2\chi_s^j\wedge\beta^{k-j}$. Fix $0<r\le1$ and take a smooth approximant $g=h_{s_0}$ within $r/2$ of $h$. For all small $s$ we have $\|h_s-g\|_\infty\le r$. Since $\chi_s\ge c_0\beta$, \eqref{eq:base-factor} with $S=\chi_s^{j-1}\wedge\beta^{k-j}$ gives
\begin{equation}\label{eq:mixed-step}
 M_j\le Cr E_{\chi_s}(W)+C_r M_{j-1},\qquad 1\le j\le k,
\end{equation}
where $C$ is independent of $r,s$ and $C_r\ge1$ depends on $g$. Choose $Cr\le a/2$. Applying the same estimate to $M_{j-1}$ with energy coefficient at most $a/(2C_r)$ and continuing in this way bounds $M_k$ by $aE_{\chi_s}(W)$ plus a fixed multiple of $M_0$. Only finitely many approximants are involved, so one choice of $s$ suffices for all the steps. Since $M_0=k!\|W\|_\beta^2$, this gives \eqref{eq:base-criterion}.

We now return to $\Omega$. For all sufficiently small $\tau$ and every $v\in H^1_0(\Omega,A)$ we have
\begin{equation}\label{eq:average-transfer}
 \|v\|_A^2\le Ca E_A(v)+C K(a)\|P_\tau v\|_\beta^2,
\end{equation}
with $C$ independent of $a$ and $K(a)$. To see this, fix $a$, choose $s$ in \eqref{eq:base-criterion} and then $\tau$ so small that $\delta K(a)\le a$ and the error in \eqref{eq:fiber-variance} is at most $a$. Such a choice is possible by first requiring $\|h_s-h\|_\infty<a/(2K(a))$. For smooth Dirichlet $v$, take the approximant $u$ from Lemma~\ref{lem:comparison-test}. We have $E_B(u)\le 2^{m-1}E_G(u)\le 2^{m-1}E_A(v)$. Applying \eqref{eq:fiber-variance} and \eqref{eq:base-criterion} gives
\[
 \|u\|_B^2\le Ca E_A(v)+C K(a)\|Pu\|_\beta^2.
\]
By \eqref{eq:compare-average} the two norms differ from $\|v\|_A$ and $\|P_\tau v\|_\beta$, respectively, by at most $C\sqrt{\delta E_A(v)}$. Squaring and using $\delta K(a)\le a$ proves \eqref{eq:average-transfer}. Density and \eqref{eq:fiber-density} extend it to Dirichlet data.
If $P_\tau v_\tau\to0$ and the energies stay bounded, take first $\tau\to0$ and then $a\to0$ in \eqref{eq:average-transfer}.
\end{proof}

\section{The limit of the scalar curvature term}\label{sec:curvature}

We continue to write $A=A_\tau$ and $B=B_{\tau,s}$. Put $f_\tau=\tau f\circ\Phi_{-\log\tau}$ and $R_\tau=R\circ\Phi_{-\log\tau}$. Here $R_\tau$ denotes the pullback of $R$, so the scalar curvature of $A$ is $\tau^{-1}R_\tau$. We have $d\mu_A=\tau^k\Phi_{-\log\tau}^*dV$, $0\le R_\tau\le R_*$, $|df_\tau|_A^2=f_\tau-\tau R_\tau$ and $0\le f_\tau-h\le R_*\tau$. Taking the trace of $A=\tau\omega+\ddc p_\tau$ and using $\Delta_A f_\tau=m-R_\tau$, we obtain
\begin{equation}\label{eq:curvature-trace}
 R_\tau=\tr_A(\tau\omega)-\Delta_A(f_\tau-p_\tau),\qquad
 \|f_\tau-p_\tau\|_\infty\longrightarrow0.
\end{equation}
For $B$, each term of the volume expansion with $j$ horizontal factors has $m-j$ factors of $\tau\omega$. The leading term therefore gives the coefficient $m-k=\ell$ in the trace. We show that the same coefficient is obtained for the scalar curvature tested against functions of bounded energy.

\begin{theorem}\label{thm:curvature-limit}
If $v_\tau\in H^1_0(\Omega,A_\tau)$ and $\sup_\tau(\|v_\tau\|_{A_\tau}^2+E_{A_\tau}(v_\tau))<\infty$, then
\[
 \lim_{\tau\to0}\int_\Omega(R_\tau-\ell)v_\tau^2\,d\mu_{A_\tau}=0.
\]
\end{theorem}
\begin{proof}
By homogeneity suppose $\|v_\tau\|_A^2+E_A(v_\tau)\le1$ and use smooth approximations at each $\tau$. For the test function $u$ from Lemma~\ref{lem:comparison-test}, we have $E_G(u)+\|u\|_G\le C$ and $\|\ddc u\|_G\le C/\sqrt\delta$. Since $R_\tau$ is bounded, replacing $v_\tau$ by $u$ in the curvature integral costs at most $C\sqrt\delta$. Since $0\le f_\tau-h\le R_*\tau$, the definition of $\delta$ gives $\|f_\tau-p_\tau\|_\infty\le C\delta$. Apply \eqref{eq:mixed-comparison} first to the Laplacian term in that identity, then to the differences of the volume forms and of
\[
 \tr_A(\tau\omega)\frac{A^m}{m!}=\tau\omega\wedge\frac{A^{m-1}}{(m-1)!}
 \quad\text{and}\quad \tau\omega\wedge\frac{B^{m-1}}{(m-1)!}.
\]
Every factor in these differences other than $A-B=\ddc(p_\tau-\pi^*h_s)$ is bounded by $2G$, since $\tau\omega\le B$. It follows that
\[
 \left|\int_\Omega(R_\tau-\ell)u^2\,d\mu_A
      -\int_\Omega(\tr_B(\tau\omega)-\ell)u^2\,d\mu_B\right|
  \le C\sqrt\delta.
\]
In the expansion of $d\mu_B$, wedging one copy of $\tau\omega$ with $B^{m-1}/(m-1)!$ gives the $j$th term the coefficient $m-j$. Subtracting $\ell=m-k$ leaves the coefficient $k-j$. This vanishes on the leading term $d\nu_s$ and lies between $0$ and $k$ on every other term. Hence
\[
 0\le\int_\Omega(\tr_B(\tau\omega)-\ell)u^2\,d\mu_B
 \le k\int_\Omega u^2(d\mu_B-d\nu_s)\le k\,o_s(1)E_B(u),
\]
by the two nonnegative terms in the proof of \eqref{eq:fiber-variance}.
Here $E_B(u)\le2^{m-1}E_G(u)\le2^{m-1}$. Let $\tau\to0$ at fixed $s$, then $s\to0$. Both errors vanish.
\end{proof}

\subsection{Volume of potential sublevels}

Li-Zhang prove two-sided bounds of order $r^{2k}$ for geodesic balls, and obtain a limiting volume coefficient when $J\nabla f$ generates a circle \cite[Proposition~7.2]{r19}. For potential sublevels we can pass from circle generators to $J\nabla f$ by comparing their Hamiltonians.

\begin{corollary}\label{cor:sublevel-ratio}
Let $V(T)=\Vol\{f<T\}$ and $k=\dim_{\mathbb C}Y$. There is a constant $a_M\in(0,\infty)$ such that
\[
 \lim_{T\to\infty}\frac{V(T)}{T^k}=a_M,\qquad
 \lim_{T\to\infty}\frac{V(\lambda T)}{V(T)}=\lambda^k\quad(\lambda>0).
\]
\end{corollary}
\begin{proof}
Let $\xi=JX$ and denote the closure of its flow in the isometry group by $\mathbb T$. Normalize the moment map $\mu$ of $\mathbb T$ to vanish at a minimum point $p$ of $f$. With $du_\eta=-\iota_\eta\omega$ for $u_\eta=\langle\mu,\eta\rangle$, we have $u_\xi=F:=f-f(p)$. The moment image is convex and its slice at height one is compact \cite[proof of Lemma~3.3]{r31}. For $F(x)\ge1$, the segment from $0$ to $\mu(x)$ meets this slice at $\mu(x)/F(x)$. Thus for each $0<\varepsilon<1$ we can choose a rational direction $\eta$ so close to $\xi$ that
\[
 |u_\eta-F|\le\varepsilon F\qquad\text{on }\{F\ge1\}.
\]
In particular $u_\eta$ is proper and bounded below. Its critical set is compact \cite[Proposition~3.5]{r31}. Above the critical levels, the circle reduction formula \cite[(7.7)--(7.8)]{r19} expresses $V_\eta(T)=\Vol\{u_\eta<T\}$ as a constant plus the integral of a polynomial. Replacing a primitive circle generator by a positive multiple only rescales the level parameter. Since $\Vol\{F<T\}\asymp T^k$ by \cite[Proposition~7.2]{r19} and the quadratic growth of $f$ \cite{r5}, the comparison shows that this eventual polynomial for $V_\eta$ has degree $k$ and positive leading coefficient.

By compactness of $\{F\le1\}$, for all large $T$ we have
\[
 V_\eta((1-\varepsilon)T)\le\Vol\{F<T\}\le V_\eta((1+\varepsilon)T).
\]
The leading coefficient cancels in the ratio of the outer terms. Hence the upper and lower limits of $T^{-k}\Vol\{F<T\}$ have ratio at most $((1+\varepsilon)/(1-\varepsilon))^k$. Letting $\varepsilon\downarrow0$ proves convergence to a positive finite limit. The shift by $f(p)$ preserves this limit, which gives both assertions.
\end{proof}

\section{Proof of the Liouville theorem}\label{sec:liouville}

Suppose first that $k=1$. By Li-Zhang \cite[Proposition~7.2]{r19}, the volume of a geodesic ball satisfies $\Vol B_g(o,r)\le Cr^2$ for $r\ge1$. Hence
\begin{equation}\label{eq:curve-parabolicity}
 \int_1^\infty \frac{r\,dr}{\Vol B_g(o,r)}
 \ge \frac{1}{C}\int_1^\infty \frac{dr}{r}=\infty.
\end{equation}
By Grigor'yan \cite[Theorem~7.3]{grig-parabolicity}, $M$ is parabolic. Applying the Liouville property for subharmonic functions bounded above to $-u$ proves the theorem for $k=1$.

Suppose now that $k\ge2$. We use the frequency function of Ou \cite{ou-freq} and Mai-Ou \cite{r21} on the sublevel sets $D_t=\{f<t\}$, with the normalization in \eqref{eq:shrinker}. See also Ou-Wu \cite{ou-wu} for related weighted integral estimates. For a positive harmonic function $u$, put
\begin{equation}\label{eq:ou-frequency}
 H(t)=\int_{D_t}u^2(t-f)^2\,dV,\qquad
 I(t)=\int_{D_t}|\nabla u|^2(t-f)^3\,dV,\qquad
 N(t)=\frac{I(t)}{H(t)}.
\end{equation}
We shall show that if $u$ is nonconstant, then its weighted mean is small compared with its standard deviation. Positivity gives the opposite estimate at levels where $N(t)$ is bounded.

For a smooth real test function $\phi$ on $M$, we write $H_\phi,I_\phi$ for the same integrals with $u$ replaced by $\phi$, and $N_\phi=I_\phi/H_\phi$ when $H_\phi>0$. In particular, $H_1$ is the weighted volume of $D_t$. By Corollary~\ref{cor:sublevel-ratio},
\begin{equation}\label{eq:volume}
 \Vol(D_t)\asymp t^k,\qquad H_1(t)=\int_{D_t}(t-f)^2\,dV\asymp t^{k+2},
\end{equation}
where the lower bound follows by integration on $D_{t/2}$. We take $t$ sufficiently large and write
\[
 \bar\phi(t)=\frac{1}{H_1(t)}\int_{D_t}\phi(t-f)^2\,dV.
\]
We first estimate the contribution near $\partial D_t$, where the weight vanishes.

\begin{lemma}\label{lem:ou-layer}
For every smooth real function $\phi$ on $M$ and all sufficiently large $t$,
\begin{equation}\label{eq:ou-layer}
 t\int_{D_t}\phi^2(t-f)\,dV\le C\big(H_\phi(t)+I_\phi(t)\big).
\end{equation}
\end{lemma}
\begin{proof}
Integrating $\operatorname{div}(\phi^2(t-f)^2\nabla f)$ on $D_t$ and using $\Delta f\le m$ and Young's inequality, we obtain
\[
 \int_{D_t}\phi^2(t-f)|\nabla f|^2\,dV\le mH_\phi(t)+I_\phi(t).
\]
On $D_t\setminus D_{t/2}$ we have $|\nabla f|^2=f-R\ge t/4$ for $t\ge4R_*$. On $D_{t/2}$ we have $t\le2(t-f)$. The result follows.
\end{proof}

\begin{lemma}\label{lem:ou-compactness}
For all sufficiently large $t$ and all smooth real functions $\phi$ on $M$,
\begin{equation}\label{eq:ou-poincare}
 H_\phi(t)-\bar\phi(t)^2H_1(t)\le C_P I_\phi(t).
\end{equation}
For each $B>0$ there are $c_B>0$ and $t_B$ such that if $\phi\ge0$, $t\ge t_B$ and $N_\phi(t)\le B$, then
\[
 \bar\phi(t)\ge c_B\sqrt{H_\phi(t)/H_1(t)}.
\]
Moreover, writing $\mathcal R_t=R(1-2/(t-f))$, we have
\begin{equation}\label{eq:ou-curvature}
 \left|\int_{D_t}(\mathcal R_t-\ell)\phi_1\phi_2(t-f)^2\,dV\right|
 \le\epsilon_t\prod_{i=1}^2\big(H_{\phi_i}(t)+I_{\phi_i}(t)\big)^{1/2}
\end{equation}
for all smooth real $\phi_1,\phi_2$, where $\epsilon_t\to0$ as $t\to\infty$.
\end{lemma}
\begin{proof}
Put $\tau=1/t$ and $\tilde\phi=\phi\circ\Phi_{\log t}$. Changing variables gives
\[
 \begin{aligned}
 t^{-k-2}H_\phi(t)&=\int_{\{f_\tau<1\}}\tilde\phi^2(1-f_\tau)^2\,d\mu_{A_\tau},\\
 t^{-k-2}I_\phi(t)&=\int_{\{f_\tau<1\}}|d\tilde\phi|_{A_\tau}^2(1-f_\tau)^3\,d\mu_{A_\tau}.
 \end{aligned}
\]
Since $0\le f_\tau-h\le R_*/t$, both weights are bounded below on compact subsets of $\{h<1\}$ for large $t$. For $0<d<1/4$, the part of $H_\phi(t)$ corresponding to $\{h>1-d\}$ after pullback is bounded by
\begin{equation}\label{eq:ou-tail}
 \int_{D_t\setminus D_{(1-d)t}}\phi^2(t-f)^2\,dV\le Cd\big(H_\phi(t)+I_\phi(t)\big)
\end{equation}
by \eqref{eq:ou-layer}.

Suppose \eqref{eq:ou-poincare} fails. Subtracting the weighted mean and rescaling, we obtain a sequence with $t\to\infty$, $\bar\phi=0$, $H_\phi=H_1$ and $N_\phi\to0$. Fix $d>0$ so small that $Cd<1/2$ in \eqref{eq:ou-tail}. Choose smooth base cutoffs $0\le\psi,\xi\le1$ with $\psi=1$ on $\{h\le1-d\}$, $\supp\psi\subset U'=\{h<1-d/2\}$, and $\xi=1$ on $\overline{U'}$, supported in $\{h<1\}$. The horizontal bound \eqref{eq:horizontal} controls the energy of $\xi\tilde\phi$ on $\Omega$, since $1-f_\tau$ is bounded below on the support of $\xi$. By Lemma~\ref{lem:average-compactness}, the averages $P_\tau(\xi\tilde\phi)$ converge strongly in $L^2_\beta$ along a subsequence. The local estimate \eqref{eq:pushforward-energy} gives zero weak gradient for their limit on $U'_{\rm reg}$, since $I_\phi/H_1\to0$ and $1-f_\tau$ is bounded below there. To see that $U'_{\rm reg}$ is connected, observe that a backward dilation takes any path in $Y_{\rm reg}$ joining two of its points into $U'$, and the endpoints stay in $U'$ along the dilation.

Write $c$ for the constant limit there. The averages of $\psi(\tilde\phi-c)$ equal $\psi(P_\tau(\xi\tilde\phi)-c)$ and hence tend to zero in $L^2_\beta$. By Lemma~\ref{lem:average-compactness}, the integral of $(\tilde\phi-c)^2$ over $\{h\le1-d\}$ with respect to $d\mu_{A_\tau}$ tends to zero. Since $H_{\phi-c}=(1+c^2)H_1$ and $I_{\phi-c}=I_\phi$, dividing \eqref{eq:ou-tail} for $\phi-c$ by $H_1$ and passing to the limit gives $1+c^2\le Cd(1+c^2)$, a contradiction.

For the second assertion, suppose along a sequence $t\to\infty$ that $\phi\ge0$, $H_\phi=H_1$, $N_\phi\le B$ and $\bar\phi\to0$. Choose $d$ so small that $Cd(1+B)<1/2$ in \eqref{eq:ou-tail}. Take $\xi$ as above. By \eqref{eq:fiber-density} and the lower bound for $1-f_\tau$ on the support of $\xi$, the $L^1_\beta$ norm of $P_\tau(\xi\tilde\phi)$ is at most $C_\xi\bar\phi$. Precompactness in $L^2_\beta$ gives convergence to zero in $L^2_\beta$. Lemma~\ref{lem:average-compactness} then gives convergence to zero on $\{h\le1-d\}$ in $L^2(d\mu_{A_\tau})$, contradicting \eqref{eq:ou-tail} and $H_\phi=H_1$.

For the curvature estimate, normalize $H_\phi+I_\phi\le H_1$ and put $w=(1-f_\tau)_+$. For fixed $d>0$, $v=(w-d)_+\tilde\phi$ has compact support in $\Omega$, bounded squared norm and energy at most $C(d)$. Indeed $|dw|_{A_\tau}\le1$ on $\{w>0\}$, while $w\ge d$ on the support of $v$. Apply Theorem~\ref{thm:curvature-limit} to $v$. Replacing $(w-d)_+^2$ by $w^2$ costs at most $Cd$ by $0\le w^2-(w-d)_+^2\le2dw$ and \eqref{eq:ou-layer}. Letting $d\downarrow0$ and using \eqref{eq:volume}, we obtain
\[
 \frac1{H_1}\int_{D_t}(R-\ell)\phi^2(t-f)^2\,dV\longrightarrow0
\]
uniformly under this normalization. By \eqref{eq:ou-layer}, replacing $R$ by $\mathcal R_t$ changes the quotient by at most $C/t$. Homogeneity and polarization give \eqref{eq:ou-curvature}.
\end{proof}

\begin{lemma}\label{lem:positive-growth}
Suppose that $m\ge2$. If $u$ is positive and harmonic on $M$, then
\[
 u(x)\le C_u(1+f(x))^m\qquad(x\in M).
\]
\end{lemma}

\begin{proof}
We use the level-set calculation of He-Ou \cite[Section~3]{r13} with the positive harmonic density $u$. Write $F(t)=\int_{f=t}u|\nabla f|\,dA$. Green's identity for $u$ and $f-t$ gives $F(t)=\int_{D_t}(m-R)u\,dV$. Differentiating by coarea and using $|\nabla f|^2=t-R$ on the level, we find
\begin{equation}\label{eq:level-flux}
 (t^{-m}F(t))'=(m-t)t^{-m-1}\int_{f=t}\frac{Ru}{|\nabla f|}\,dA\le0
 \qquad(t>\max\{m,R_*\}).
\end{equation}
Thus $F(t)\le C_ut^m$. Since $(t-R_*)\frac{d}{dt}\int_{D_t}u\,dV\le F(t)$, integration gives $\int_{D_t}u\,dV\le C_ut^m$ on this tail.

To obtain a pointwise bound, set $v(x,s)=e^{-R_*s}u(x)$. It satisfies $(\Delta-R-\partial_s)v=(R_*-R)v\ge0$. Apply the mean value inequality of Wu-Wu \cite[Theorem~3.4]{r32} on $B(x,1)\times(0,1)$ with exponent one and evaluate it at $(x,1/2)$, using the concentric cylinder with radius $3/4$. This gives
\[
 u(x)\le C\int_{B(x,1)}u\,dV
\]
with $C$ independent of $x$. Since $|\nabla\sqrt{1+f}|\le1/2$, we have $B(x,1)\subset\{f<C(1+f(x))\}$. The sublevel integral bound proves the claim, after increasing $C_u$ on a fixed compact set.
\end{proof}

\begin{proof}[Proof of Theorem~\ref{thm:liouville}]
Let $u>0$ be harmonic and assume that $u$ is nonconstant. With $H,I,N$ as in \eqref{eq:ou-frequency}, write
\[
 a(t)=\bar u(t),\qquad S(t)=\frac{H(t)}{H_1(t)}-a(t)^2.
\]
Thus $H_{u-a}=SH_1$ and $I_{u-a}=I$, where $a$ is held fixed at the level $t$. By \eqref{eq:ou-poincare}, $SH_1\le C_P I$.

For a smooth function $\phi$ independent of $t$, Green's identity and \eqref{eq:shrinker} give
\begin{equation}\label{eq:ou-moment}
 \begin{aligned}
 t\frac{d}{dt}\int_{D_t}\phi(t-f)^2\,dV
 &=\frac13\int_{D_t}(t-f)^3\Delta\phi\,dV\\
 &\quad+\int_{D_t}(m+2-\mathcal R_t)\phi(t-f)^2\,dV.
 \end{aligned}
\end{equation}
Indeed, both $(t-f)^3$ and its gradient vanish on the boundary. Apply \eqref{eq:ou-moment} to $1$, $u$ and $(u-a)^2$. In differentiating the variance, the term containing $a'$ vanishes since $\int_{D_t}(u-a)(t-f)^2\,dV=0$. Subtracting the contributions from $H_1'$ yields
\begin{equation}\label{eq:ou-variance}
 \begin{aligned}
 tH_1a'&=-\int_{D_t}(\mathcal R_t-\ell)(u-a)(t-f)^2\,dV,\\
 tH_1S'&=\frac23 I-\int_{D_t}(\mathcal R_t-\ell)\big((u-a)^2-S\big)(t-f)^2\,dV.
 \end{aligned}
\end{equation}
By \eqref{eq:ou-curvature}, the two integrals have absolute values at most $\epsilon_t\sqrt{H_1(SH_1+I)}$ and $\epsilon_t(2SH_1+I)$, respectively. Since $SH_1\le C_PI$, for all large $t$ we have
\begin{equation}\label{eq:ou-growth}
 tS'\ge\frac{I}{3H_1},\qquad t|a'|\le C\epsilon_t\sqrt{I/H_1}.
\end{equation}
Now $S(T)>0$ for some large $T$, and $tS'\ge S/(3C_P)$ implies $S(t)\to\infty$. Moreover,
\[
 \frac{|a'|}{(\sqrt S)'}\le C\epsilon_t\sqrt{\frac{SH_1}{I}}\longrightarrow0.
\]
Integrating from a sufficiently large fixed level gives $a(t)/\sqrt{S(t)}\to0$.

It remains to find arbitrarily large levels at which $N$ is bounded. By \eqref{eq:ou-growth} and Lemma~\ref{lem:positive-growth},
\[
 \frac{tS'}{S}\ge\frac{I}{3SH_1}\ge\frac{N}{3},\qquad
 S\le\frac{H}{H_1}\le C_u(1+t)^{2m}.
\]
Fix $B>6m$. If $N(t)>B$ for all sufficiently large $t$, integration gives $S(t)\ge ct^{B/3}$, a contradiction. Thus $N(t)\le B$ along a sequence tending to infinity. At these levels Lemma~\ref{lem:ou-compactness} gives
\[
 a(t)\ge c_B\sqrt{H(t)/H_1(t)}\ge c_B\sqrt{S(t)},
\]
contrary to $a(t)/\sqrt{S(t)}\to0$.
\end{proof}

\begin{remark}
For $k=m$, the scalar curvature estimate in \eqref{eq:ou-curvature} also follows from the level flux. Put $U(t)=\int_{D_t}R\,dV$. Taking $u=1$ in \eqref{eq:level-flux} and using nonnegativity of the flux gives $\int^\infty t^{-m}U'(t)\,dt<\infty$. For $t>T$ we have $t^{-m}(U(t)-U(T))\le\int_T^t s^{-m}U'(s)\,ds$. Thus $t^{-m}U(t)\to0$ and $\bar R(t)\to0$ by \eqref{eq:volume}.

Normalize $H_\phi+I_\phi\le H_1$ and put $q=(|\phi|-L)_+$. Then $I_q\le H_1$ and $\bar q\le H_\phi/(LH_1)\le1/L$. It follows that $H_q/H_1\to0$ uniformly as $t,L\to\infty$. Otherwise $H_q/H_1$ would stay bounded below along a sequence, so $N_q$ would be bounded and Lemma~\ref{lem:ou-compactness} would give a positive lower bound for $\bar q$. The lemma applies by smooth approximation. Since $|\phi|\le2q$ on $\{|\phi|>2L\}$,
\[
 \frac1{H_1}\int_{D_t}R\phi^2(t-f)^2\,dV\le4L^2\bar R+4R_*\frac{H_q}{H_1}.
\]
First choose $L$ large, then $t$ large. This controls the curvature term uniformly, and \eqref{eq:ou-layer} controls the term containing $(t-f)^{-1}$.
\end{remark}

\section{Dimension bounds for harmonic functions of polynomial growth}\label{sec:dimension}

We use the comparison of $L^2$ norms at nearby scales from the dimension method of Colding-Minicozzi \cite{r8,r9}, as in the sublevel arguments of He-Ou \cite[Section~3]{r13} and \cite[Section~2.2]{r14}. We first retain at least half the dimension while making the Rayleigh quotient uniformly bounded in terms of $d$.

\begin{lemma}\label{lem:gram-count}
Let $V\subset H_d(M)$ have dimension $p\ge1$. At arbitrarily large scales $T$ there is a subspace $L_T\subset H^1_0(\Omega,A_{1/T})$ of dimension at least $p/2$ such that
\[
 E_{A_{1/T}}(v)\le\Lambda\|v\|_{A_{1/T}}^2,\qquad v\in L_T,\qquad \Lambda=C(d+k+1)^2,
\]
where $C$ is independent of $V,d$ and $T$.
\end{lemma}
\begin{proof}
Let $u_1,\ldots,u_p$ be a basis of $V$. On $D_T=\{f<T\}$ form the Gram matrix $G_{ij}(T)=\int_{D_T}u_i u_j\,dV$. For large $T$ it is positive definite by unique continuation. Since $D_T\subset B(o,C\sqrt T)$ and $\Vol(D_T)\le CT^k$, Hadamard's inequality gives $\det G(T)\le C_V T^{p(d+k)}$. Put $\varepsilon=(d+k+1)^{-1}$. At arbitrarily large $T$ we have $\det G(e^{-\varepsilon}T)/\det G(T)\ge e^{-p}$, since otherwise iteration would give a growth exponent at least $p/\varepsilon>p(d+k)$.

The relative eigenvalues of $G(e^{-\varepsilon}T)$ with respect to $G(T)$ lie in $(0,1]$. Their product is at least $e^{-p}$, so at least $\lceil p/2\rceil$ of them are at least $e^{-2}$. On the span of the corresponding eigenvectors we have
\begin{equation}\label{eq:gram}
 \int_{D_{e^{-\varepsilon}T}}u^2\,dV\ge e^{-2}\int_{D_T}u^2\,dV.
\end{equation}
Choose $\eta$ equal to one on $D_{e^{-\varepsilon}T}$, zero outside $D_T$, and linear in $f$ between these levels. There $|\nabla f|^2\le T$ and $1-e^{-\varepsilon}\ge c\varepsilon$, so $|\nabla\eta|^2\le C/(T\varepsilon^2)$. Testing $\Delta u=0$ with $\eta^2u$ and using \eqref{eq:gram}, we obtain for every $u$ in this span
\[
 \int_M|\nabla(\eta u)|^2\,dV=\int_M u^2|\nabla\eta|^2\,dV
 \le \frac{C}{T\varepsilon^2}\int_M (\eta u)^2\,dV.
\]
Now set $\tau=1/T$. The pullback $v=(\eta u)\circ\Phi_{\log T}$ is supported in $\{f_\tau\le1\}\subset\pi^{-1}\{h\le1\}$, which lies in $\Omega$ by our choice of $D$. By \eqref{eq:rescaled-form}, the Rayleigh quotient of $v$ in $A_\tau$ is exactly $T$ times that of $\eta u$ in the original metric. It is therefore bounded by $\Lambda=C\varepsilon^{-2}$. The map $u\mapsto v$ is injective on the chosen span by \eqref{eq:gram}. Its image is the required space $L_T$.
\end{proof}

To count these functions we use the averages $P_{1/T}v$. Lemma~\ref{lem:average-compactness} bounds their energies on the base. To bound the loss in their $L^2$ norms in terms of $\Lambda$, we use the modulus of continuity of $h$.

\begin{lemma}\label{lem:holder}
On a neighborhood of $\overline D$, $h$ is H\"older continuous of some order $0<\gamma\le1$ in the ambient Euclidean distance. Put $b=2/\gamma$. Given $0<\varepsilon\le1$, for all sufficiently small $s$ we have
\begin{equation}\label{eq:base-norm-bound}
 \int_{D_{\rm reg}} W^2\chi_s^k\le C\varepsilon E_{\chi_s}(W)
       +C\varepsilon^{1-b^k}\|W\|_\beta^2,
 \qquad W\in H^1_0(D_{\rm reg},\chi_s).
\end{equation}
\end{lemma}
\begin{proof}
The local H\"older bound of \cite[(2.19), (4.7)]{r20} for $f_\tau$ passes to its uniform limit $\pi^*h$. After multiplying $h$ by a smooth ambient cutoff equal to one near $\overline D$, its pullback has compact support by properness. Taflin's estimate for proper surjective holomorphic maps \cite[Proposition~2.8]{taflin} gives the H\"older bound on the base.

Extend $h$ from a compact neighborhood of $\overline D$ in $Y$ to a H\"older function on the ambient space, using $\inf_y(h(y)+C|x-y|^\gamma)$. Convolution at radius $r\le1$ gives a smooth function $g_r$ with $\|h-g_r\|_\infty\le Cr^\gamma$ on $\overline D$ and $\ddc g_r\le Cr^{\gamma-2}\beta$ there. The derivative estimate follows by subtracting the value at the center before integrating against the second derivatives of the mollifier.

We now keep track of the coefficient in \eqref{eq:mixed-step}. With $M_j$ as in the proof of Lemma~\ref{lem:average-compactness}, take $r=\varepsilon^{1/\gamma}$ and $s$ so small that $\|h_s-h\|_\infty\le\varepsilon$. Since $r^{\gamma-2}=\varepsilon^{1-b}$, \eqref{eq:base-factor} with $g=g_r$ gives
\[
 M_j\le C\varepsilon E_{\chi_s}(W)+C\varepsilon^{1-b}M_{j-1},\qquad 1\le j\le k.
\]
We claim that $M_j\le C_j(\varepsilon E_{\chi_s}(W)+\varepsilon^{1-b^j}M_0)$. This is immediate for $j=0$. Apply the induction hypothesis to $M_{j-1}$ with $\varepsilon^b$ in place of $\varepsilon$. The energy coefficient is of order $\varepsilon^{1-b}\varepsilon^b=\varepsilon$, and the exponent of the last term is $1-b+b(1-b^{j-1})=1-b^j$. We choose $s$ sufficiently small for all $k$ steps. Taking $j=k$ proves \eqref{eq:base-norm-bound}.
\end{proof}

\begin{proof}[Proof of Theorem~\ref{thm:dimension}]
Fix a $p$-dimensional subspace of $H_d(M)$ and take $L_T$ and $\Lambda$ from Lemma~\ref{lem:gram-count}. Lemma~\ref{lem:holder} gives \eqref{eq:base-criterion} with $K(a)=C a^{1-b^k}$, after rescaling $\varepsilon$ by a fixed constant. Thus \eqref{eq:average-transfer}, for $A=A_{1/T}$, reads
\begin{equation}\label{eq:true-average}
 \|v\|_A^2\le Ca E_A(v)+Ca^{1-b^k}\|P_{1/T}v\|_\beta^2.
\end{equation}
Choose $a=c/(1+\Lambda)$ with $c$ small and take a good scale $T$ sufficiently large. On $L_T$ the first term in \eqref{eq:true-average} is at most $\|v\|_A^2/2$. Thus $P_{1/T}$ is injective on $L_T$, and Lemma~\ref{lem:average-compactness} gives
\[
 E_\beta(P_{1/T}v)\le C E_A(v)\le C\Lambda\|v\|_A^2
       \le C(1+\Lambda)^{b^k}\|P_{1/T}v\|_\beta^2.
\]
Extend the averages by zero to $\overline Y_{\rm reg}$. By the metric comparison in Section~\ref{sec:compactness}, their Rayleigh quotients for the Fubini--Study metric are at most $C(1+\Lambda)^{b^k}$. The min--max principle gives at least $\lceil p/2\rceil$ eigenvalues of $L_{\rm FS}$ below or equal to this bound. Taking $t=(1+\Lambda)^{-b^k}$ in the heat trace estimate, we obtain
\[
 \frac p2 e^{-C}\le\operatorname{Tr}(e^{-tL_{\rm FS}})
 \le Ct^{-k}=C(1+\Lambda)^{kb^k}\le C_M(1+d)^{2k(2/\gamma)^k}.
\]
Since the bound holds for every finite-dimensional subspace of $H_d(M)$, this proves Theorem~\ref{thm:dimension}.
\end{proof}

\noindent\textbf{Acknowledgements.}
The first author is partially supported by NSFC grants No. 12401074, No. 12371061, and No. 12371081. The second author is partially supported by China Postdoctoral Science Foundation grants No. 2025M773091 and No. T2026T190818. The third author is partially supported by NSFC grant No. 12601097 and Yancheng Fundamental Research Program grant No. YCBK2026125.

\medskip
\noindent\textbf{Use of AI tools.} The main result was first studied in 2022 by the fisrt author. Rcecently, insipired by the papers of Li-Zhang \cite{r19, r20}, we developed a method for proving the Liouville theorem.  ChatGPT (OpenAI) assisted with the English text, the organization of the proofs and the checking of calculations. The authors take full responsibility for the mathematical arguments and the final text.

\end{document}